\documentclass[12pt,a4paper]{article}
\usepackage{amsmath}  
\usepackage{amssymb}  
\usepackage{mathrsfs} 
\usepackage{graphicx}
\usepackage{color}
\usepackage{epstopdf}
\usepackage[english]{babel}
\usepackage{amsthm}
\usepackage{cite}
\usepackage{tikz}
\usepackage{enumitem}  
\tikzset{->-/.style={decoration={
			markings,
			mark=at position #1 with {\arrow{>}}},postaction={decorate}}}
\usetikzlibrary{shapes,backgrounds,calc}
\usepackage{graphics}

\usepackage{amssymb, mathrsfs, amsfonts}
\newtheorem{theorem}{Theorem}
\newtheorem{corollary}{Corollary}
\newtheorem{lemma}{Lemma}

\newtheorem{remark}{Remark}
\newtheorem{example}{Example}

\usepackage{caption}
\usepackage{subcaption}
\usepackage{setspace}

\title{Matrix Spread Bounds via Positive Linear Maps and Applications}
\author{
	{Mamta Verma$^1$, Ravinder Kumar$^1$  }\\
	\\
	$^1${\small
		Department of Mathematics and Computing,}\\
	{\small Dr B. R. Ambedkar National Institute of Technology, Jalandhar, 144008, India.}\\
	{\small E-mail:
		mamtav.ma.22@nitj.ac.in; mamtavermag98765@gmail.com}\\
	{ \small thakurrk@nitj.ac.in; ravithakur557@gmail.com}\\
}
\date{\quad}
\begin{document}
	\maketitle
	\begin{abstract}
		We present refinements of several classical lower bounds for the spread of Hermitian matrices, including the Bhatia--Sharma, Wolkowicz--Styan, and Barnes--Hoffman bounds, using the Bhatia--Davis and Bhatia--Sharma inequalities. As an application, we derive lower bounds for the signless Laplacian spread of graphs in terms of vertex degrees, common neighbors, the number of edges, and the first Zagreb index. In particular, the proposed bounds improve several existing estimates due to Andrade et al. Numerical examples are provided to demonstrate the improvements over existing bounds and the independence of the proposed estimates.
		
	\end{abstract}
	
	

	\section{Introduction}
	
	Let $\mathbb{M}_n\left(\mathbb{C}\right)$ denote the algebra of all
	$n\times n$ complex matrices, and let $I_n$ denote the identity matrix
	of order $n$. A linear map
	$\Phi:\mathbb{M}_n\left(\mathbb{C}\right)\rightarrow
	\mathbb{M}_k\left(\mathbb{C}\right)$ is called \emph{positive} if
	$\Phi\left(A\right)$ is positive semidefinite whenever $A$ is positive
	semidefinite, and \emph{unital} if
	$\Phi\left(I_n\right)=I_k$. When $k=1$, such a map is called a
	positive unital linear functional and is denoted by the lowercase
	letter $\varphi$.
	
	Let $A\in\mathbb{M}_n\left(\mathbb{C}\right)$ have eigenvalues
	$\lambda_1\left(A\right),\ldots,\lambda_n\left(A\right)$. The spread
	of $A$, introduced by Mirsky \cite{Mirsky}, is defined by
	\begin{equation*}
		\operatorname{spd}\left(A\right)
		=
		\max_{1\leq i,j\leq n}
		\left|
		\lambda_i\left(A\right)-\lambda_j\left(A\right)
		\right|.
	\end{equation*}
	Let $r\left(A\right)$ denote the radius of the smallest disk in the
	complex plane containing all the eigenvalues of $A$, and let
	$
	\Delta\left(A\right)
	=
	\inf_{z\in\mathbb{C}}
	\left\|A-zI_n\right\|
	$
	denote the distance of $A$ from the scalar matrices, where
	$\left\|\cdot\right\|$ denotes the operator norm. In particular, for
	a Hermitian matrix $A$,
	$
	\left\|A\right\|
	=
	\max_i\left|\lambda_i\left(A\right)\right|.
	$
	If $A$ is Hermitian, then
	\begin{equation*}
		\Delta\left(A\right)
		=
		r\left(A\right)
		=
		\frac{1}{2}\operatorname{spd}\left(A\right).
	\end{equation*}
	
	The problem of estimating the spread of a matrix has been extensively studied in matrix analysis. Numerous lower bounds for the spread have been established in terms of the matrix entries; see, for example, \cite{Mirsky,JohnsonKumarWolkowicz1985,BarnesHoffman1994,JiangZhan1997, LinGuo2018, MerikoskiKumar2003,WolkowiczStyan1980,SharmaPal2022}. One of the classical lower bounds for the spread is due to Mirsky \cite{Mirsky}. For a Hermitian matrix $A=\left[a_{ij}\right]$, it gives
	\begin{equation}\label{eq:intro-mirsky}
		\operatorname{spd}\left(A\right)^2
		\geq
		\max_{i\neq j}
		\left\{
		\left(a_{ii}-a_{jj}\right)^2
		+
		4\left|a_{ij}\right|^2
		\right\}.
	\end{equation}
	Barnes and Hoffman \cite{BarnesHoffman1994} obtained a lower bound for
	normal matrices which also strengthens
	\eqref{eq:intro-mirsky}, when $A$ is Hermitian. In particular, if
	$A=\left[a_{ij}\right]$ is a normal matrix, then
	\begin{equation}\label{eq:intro-barnes}
		4r\left(A\right)^2
		\geq
		\max_{i,j}
		\left\{
		\left|a_{ii}-a_{jj}\right|^2
		+
		2\sum_{k\neq i}\left|a_{ki}\right|^2
		+
		2\sum_{k\neq j}\left|a_{kj}\right|^2
		\right\}.
	\end{equation}
	
	Positive unital linear maps provide another important approach to
	studying the spread of matrices. An important connection between positive unital linear maps and the
	spread of Hermitian matrices was established by Bhatia and Davis
	\cite{BhatiaDavis}. In particular, they proved that if $\Phi:\mathbb{M}_n\left(\mathbb{C}\right)\rightarrow
	\mathbb{M}_k\left(\mathbb{C}\right)$ is a
	positive unital linear map and $A$ is a Hermitian matrix whose spectrum
	is contained in $\left[m,M\right]$, then
	\begin{equation}\label{eq:intro-bhatia-davis}
		\Phi\left(A^2\right)
		-
		\Phi\left(A\right)^2
		\leq
		\left(
		MI_k-\Phi\left(A\right)
		\right)
		\left(
		\Phi\left(A\right)-mI_k
		\right)
		\leq
		\frac{\left(M-m\right)^2}{4}I_k.
	\end{equation}
	Bhatia and Sharma \cite{BhatiaSharma2012} extended this result to
	arbitrary matrices. They proved that for any positive unital linear map
	$\Phi:\mathbb{M}_n\left(\mathbb{C}\right)\rightarrow
	\mathbb{M}_k\left(\mathbb{C}\right)$ and any
	$A\in\mathbb{M}_n\left(\mathbb{C}\right)$,
	\begin{equation}\label{eq:intro-bhatia-sharma}
		\Phi\left(A^{*}A\right)
		-
		\Phi\left(A\right)^{*}\Phi\left(A\right)
		\leq
		\Delta\left(A\right)^2.
	\end{equation}
	Inequalities \eqref{eq:intro-bhatia-davis} and
	\eqref{eq:intro-bhatia-sharma} are particularly useful for obtaining
	lower bounds for $\operatorname{spd}\left(A\right)$ and
	$\Delta\left(A\right)$, respectively. An important point in their
	application is the choice of the positive unital linear map $\Phi$.
	Different choices of $\Phi$ lead to different expressions on the
	left-hand sides of these inequalities and, consequently, to different
	lower bounds.
	
	Using suitable choices of positive unital linear maps, Bhatia and
	Sharma \cite{BhatiaSharma2014,BhatiaSharma2016} obtained several
	interesting lower bounds for arbitrary and normal matrices. In
	particular, they showed that a number of well-known bounds can be
	obtained or strengthened through appropriate choices of $\Phi$,
	including bounds related to those of Mirsky \cite{Mirsky}, Barnes and
	Hoffman \cite{BarnesHoffman1994}, and Jiang and Zhan
	\cite{JiangZhan1997}.
	
	In particular, Bhatia and Sharma \cite{BhatiaSharma2016} obtained the
	following lower bounds for arbitrary matrices. If
	\begin{equation}\label{eq:cond}
		\left|
		\sum_{k\neq i}\left|a_{ki}\right|^2
		-
		\sum_{k\neq j}\left|a_{kj}\right|^2
		\right|
		\leq
		\left|a_{ii}-a_{jj}\right|^2,
	\end{equation}
	then
	\begin{equation}\label{eq:bound}
		4\Delta\left(A\right)^2
		\geq
		\max_{i, j}
		\left\{
		2\sum_{k\neq i}\left|a_{ki}\right|^2
		+
		2\sum_{k\neq j}\left|a_{kj}\right|^2
		+
		\left|a_{ii}-a_{jj}\right|^2
		+
		\frac{
			\left(
			\sum_{k\neq i}\left|a_{ki}\right|^2
			-
			\sum_{k\neq j}\left|a_{kj}\right|^2
			\right)^2
		}{
			\left|a_{ii}-a_{jj}\right|^2
		}
		\right\}.
	\end{equation}
	If the reverse of inequality \eqref{eq:cond} holds, then
	\begin{equation}\label{eq:reverse}
		\Delta\left(A\right)^2
		\geq
		\max_i
		\sum_{k\neq i}\left|a_{ki}\right|^2.
	\end{equation}
	
	For normal matrices, \eqref{eq:bound} provides a refinement of the
	Barnes--Hoffman bound \eqref{eq:intro-barnes}. Moreover, Bhatia and
	Sharma \cite{BhatiaSharma2016} showed that, for Hermitian matrices,
	their result recovers Theorem~5 of Jiang and Zhan
	\cite{JiangZhan1997} when $a_{ii}\neq a_{jj}$, whereas when
	$a_{ii}=a_{jj}$ their corresponding result gives a sharper lower bound
	for the spread. More recently, positive unital linear functionals were
	employed in \cite{VermaKumarJOA,VermaKumarLAA} to obtain inequalities
	involving eigenvalues. These results further
	demonstrate the importance of positive linear maps in obtaining
	spectral estimates. For further details on matrices and positive linear maps, see
	\cite{BhatiaBook,HornJohnson,BhatiaSharma2012}.
	
	Another useful lower bound for the spread, involving trace quantities,
	was established by Wolkowicz and Styan \cite{WolkowiczStyan1980}.
	For a matrix $A\in\mathbb{M}_n\left(\mathbb{C}\right)$ with real
	eigenvalues, their estimate is
	\begin{equation}\label{eq:trace-bound}
		\operatorname{spd}\left(A\right)^2
		\geq
		4\left(
		\frac{\operatorname{tr}\left(A^2\right)}{n}
		-
		\left(
		\frac{\operatorname{tr}\left(A\right)}{n}
		\right)^2
		\right).
	\end{equation}
	For Hermitian matrices, \eqref{eq:trace-bound} also follows from the
	Bhatia--Davis inequality \eqref{eq:intro-bhatia-davis} by choosing
	$
	\varphi\left(A\right)
	=
	\frac{\operatorname{tr}\left(A\right)}{n}.
	$
	
	Motivated by these developments, we introduce new families of
	parameterized positive unital linear maps and functionals and apply
	the Bhatia--Davis and Bhatia--Sharma inequalities to derive new lower
	bounds for the spread of Hermitian and arbitrary matrices, respectively.
	We also specialize our bounds to the 
	signless Laplacian matrix of a simple
	graph, obtaining estimates in terms of degrees and common neighbors.
	
	\section{Main Results}
	Throughout this section, for $A=\left(a_{ij}\right)\in\mathbb{M}_n\left(\mathbb{C}\right)$, we use the notation
	\begin{equation*}
		r_i\left( A\right) =r_i
		=
		\sum_{k\neq i}\left|a_{ki}\right|^2,
		\qquad
		h_{ij}\left(A\right)
		=
		2r_i+2r_j+\left|a_{ii}-a_{jj}\right|^2.
	\end{equation*}
	We further define the following sets of admissible ordered pairs:
	\begin{equation*}
		\mathcal{I}_1\left(A\right)
		=
		\left\{(i,j):1\leq i,j\leq n,\quad i\neq j,\quad
		a_{ii}\neq a_{jj},\quad
		|r_i-r_j|\leq|a_{ii}-a_{jj}|^2\right\},
	\end{equation*}
	\begin{equation*}
		\mathcal{I}_2\left(A\right)
		=
		\left\{(i,j):1\leq i,j\leq n,\quad i\neq j,\quad
		a_{ii}=a_{jj},\quad
		r_i=r_j\right\},
	\end{equation*}
	\begin{equation*}
		\mathcal{I}_3\left(A\right)
		=
		\left\{(i,j):1\leq i,j\leq n,\quad i\neq j,\quad
		|r_i-r_j|>|a_{ii}-a_{jj}|^2\right\}.
	\end{equation*}
	We first establish the following lower bounds for the spread of a Hermitian matrix, which improve upon the corresponding Bhatia--Sharma bounds in \eqref{eq:bound} and \eqref{eq:reverse}.
	\begin{theorem}\label{thm3}
		Let $A=\left(a_{ij}\right)\in \mathbb{M}_n\left(\mathbb{C}\right)$ be
		Hermitian. Then the following assertions hold.
		
		\begin{enumerate}[label=\textnormal{(\roman*)}]
			
			\item
			If $\mathcal{I}_1\left(A\right)\neq\varnothing$, then
			\begin{equation}\label{eq:case1-bound}
				\operatorname{spd}\left(A\right)^2
				\geq
				\max_{(i,j)\in\mathcal{I}_1\left(A\right)}
				\left\{
				h_{ij}\left(A\right)
				+
				\frac{\left(r_i-r_j\right)^2}
				{\left(a_{ii}-a_{jj}\right)^2}
				+
				4g_{ij}^{(1)}\left(A\right)
				\right\},
			\end{equation}
			where
			\begin{equation*}
				g_{ij}^{(1)}\left(A\right)
				=
				\begin{cases}
					\dfrac{\left|\alpha_1\right|^2}
					{4\left|a_{ij}\right|^2},
					&
					a_{ij}\neq0
					\text{ and }
					\dfrac{\left|\alpha_1\right|}
					{2\left|a_{ij}\right|^2}
					\leq
					\beta_1,
					\\[3mm]
					\beta_1\left|\alpha_1\right|
					-
					\beta_1^2\left|a_{ij}\right|^2,
					&
					\text{otherwise},
				\end{cases}
			\end{equation*}
			with
			\begin{equation*}
				\alpha_1
				=
				\sum_{k\neq i,j}a_{ik}a_{kj}
				-
				\frac{r_i-r_j}
				{a_{ii}-a_{jj}}a_{ij},
				\qquad
				\beta_1
				=
				\frac{
					\sqrt{
						\left(a_{ii}-a_{jj}\right)^4
						-
						\left(r_i-r_j\right)^2
					}
				}
				{\left(a_{ii}-a_{jj}\right)^2}.
			\end{equation*}
			
			\item
			If $\mathcal{I}_2\left(A\right)\neq\varnothing$, then
			\begin{equation}\label{eq:case2-bound}
				\operatorname{spd}\left(A\right)^2
				\geq
				4\max_{(i,j)\in\mathcal{I}_2\left(A\right)}\left\{
				r_i
				+
				g_{ij}^{(2)}\left(A\right)
				\right\},
			\end{equation}
			where
			\begin{equation*}
				g_{ij}^{(2)}\left(A\right)
				=
				\begin{cases}
					\dfrac{\left|\alpha_2\right|^2}
					{4\left|a_{ij}\right|^2},
					&
					a_{ij}\neq0
					\text{ and }
					\dfrac{\left|\alpha_2\right|}
					{2\left|a_{ij}\right|^2}
					\leq1,
					\\[3mm]
					\left|\alpha_2\right|
					-
					\left|a_{ij}\right|^2,
					&
					\text{otherwise},
				\end{cases}
			\end{equation*}
			with
			\begin{equation*}
				\alpha_2
				=
				\sum_{k\neq i,j}a_{ik}a_{kj}.
			\end{equation*}
			
			\item
			If $\mathcal{I}_3\left(A\right)\neq\varnothing$, then
			\begin{equation}\label{eq:case3-bound}
				\operatorname{spd}\left(A\right)^2
				\geq
				\max\left\{
				4\max_{1\leq k\leq n}r_k,\,
				4\max_{(i,j)\in\mathcal{I}_3\left(A\right)}s_{ij}
				\right\},
			\end{equation}
			where
			\begin{equation*}
				s_{ij}
				=
				\frac{r_i+r_j}{2}
				+
				\frac{3}{4}
				\left(a_{ii}-a_{jj}\right)^2
				-
				\frac{\left(a_{ii}-a_{jj}\right)^6}
				{4\left(r_i-r_j\right)^2}
				+
				g_{ij}^{(3)}\left(A\right),
			\end{equation*}
			and
			\begin{equation*}
				g_{ij}^{(3)}\left(A\right)
				=
				\begin{cases}
					\dfrac{\left|\alpha_3\right|^2}
					{4\left|a_{ij}\right|^2},
					&
					a_{ij}\neq0
					\text{ and }
					\dfrac{\left|\alpha_3\right|}
					{2\left|a_{ij}\right|^2}
					\leq
					\beta_3,
					\\[3mm]
					\beta_3\left|\alpha_3\right|
					-
					\beta_3^2\left|a_{ij}\right|^2,
					&
					\text{otherwise},
				\end{cases}
			\end{equation*}
			with
			\begin{equation*}
				\alpha_3
				=
				\sum_{k\neq i,j}a_{ik}a_{kj}
				-
				\frac{\left(a_{ii}-a_{jj}\right)^3}
				{r_i-r_j}a_{ij},
				\qquad
				\beta_3
				=
				\sqrt{
					1-
					\frac{\left(a_{ii}-a_{jj}\right)^4}
					{\left(r_i-r_j\right)^2}
				}.
			\end{equation*}
			
		\end{enumerate}
	\end{theorem}
	\begin{proof}
		Let $i,j\in\left\{1,\ldots,n\right\}$ with $i\neq j$ and
		$0\leq p\leq1$. For $X=(x_{kl})\in\mathbb{M}_n(\mathbb{C})$, define
		$\Phi:\mathbb{M}_n\left(\mathbb{C}\right)\rightarrow
		\mathbb{M}_2\left(\mathbb{C}\right)$ by
		\begin{equation}\label{eq:phi-map}
			\Phi\left(X\right)
			=
			\begin{bmatrix}
				px_{ii}+\left(1-p\right)x_{jj}
				&
				\beta x_{ij}
				\\
				\beta x_{ji}
				&
				px_{ii}+\left(1-p\right)x_{jj}
			\end{bmatrix}.
		\end{equation}
		Then $\Phi$ is a positive unital linear map for
		$
		0\leq\beta\leq2\sqrt{p\left(1-p\right)}.
		$
		Indeed, if $X=(x_{kl})\geq0$, then
		$|x_{ij}|\leq\sqrt{x_{ii}x_{jj}}$ and
		\begin{equation*}
			2\sqrt{p(1-p)}\,|x_{ij}|
			\leq px_{ii}+(1-p)x_{jj}.
		\end{equation*}
		Thus $\Phi(X)\geq0$ for every admissible $\beta$, while direct
		substitution gives $\Phi(I_n)=I_2$.
		Consequently, applying $\Phi$ to $A$ and $A^2$, a direct computation gives
		\begin{equation}\label{eq:phi-norm}
			\left\|
			\Phi\left(A^2\right)-\Phi\left(A\right)^2
			\right\|
			=
			pr_i+\left(1-p\right)r_j
			+
			p\left(1-p\right)
			\left(a_{ii}-a_{jj}\right)^2
			+
			\beta\left|t_{ij}\right|
			-
			\beta^2\left|a_{ij}\right|^2,
		\end{equation}
		where
		\begin{equation*}
			t_{ij}
			=
			\sum_{k\neq i,j}a_{ik}a_{kj}
			+
			\left(2p-1\right)
			\left(a_{jj}-a_{ii}\right)a_{ij}.
		\end{equation*}
		We now present the proof of the theorem by considering the following three cases.
		
		\medskip
		
		\noindent
		\textbf{Case 1.}
		Suppose that $(i,j)\in\mathcal{I}_1\left(A\right)$.
		Choose
		\begin{equation*}
			p^*
			=
			\frac{1}{2}
			+
			\frac{r_i-r_j}
			{2\left(a_{ii}-a_{jj}\right)^2}.
		\end{equation*}
		Then $0\leq p^*\leq1$. Moreover,
		\begin{equation*}
			2\sqrt{p^*\left(1-p^*\right)}
			=
			\frac{
				\sqrt{
					\left(a_{ii}-a_{jj}\right)^4
					-
					\left(r_i-r_j\right)^2
				}
			}
			{\left(a_{ii}-a_{jj}\right)^2}.
		\end{equation*}
		Substituting $p=p^*$ into \eqref{eq:phi-norm}, we obtain
		\begin{equation}\label{eq:case1}
			\begin{aligned}
				\left\|
				\Phi\left(A^2\right)-\Phi\left(A\right)^2
				\right\|
				={}
				\frac{r_i+r_j}{2}
				+
				\frac{\left(a_{ii}-a_{jj}\right)^2}{4}
				+
				\frac{\left(r_i-r_j\right)^2}
				{4\left(a_{ii}-a_{jj}\right)^2}
				+
				\beta\left|\alpha_1\right|
				-
				\beta^2\left|a_{ij}\right|^2
				=f\left(\beta\right)~\text{(say).}
			\end{aligned}
		\end{equation}
		By the Bhatia--Davis inequality \eqref{eq:intro-bhatia-davis} applied to \eqref{eq:case1}, it follows that
		\begin{equation}\label{spd1}
			\operatorname{spd}\left(A\right)^2
			\geq
			4f\left(\beta\right).
		\end{equation}
		The function $f$ attains its maximum at
		$
		\beta^*
		=
		\frac{|\alpha_1|}
		{2|a_{ij}|^2},
		$
		provided that $a_{ij}\neq0$ and $\beta^*\le\beta_1$. Otherwise, the maximum of $f$ on $[0,\beta_1]$ is attained at $\beta=\beta_1$. Maximizing over $(i,j)\in\mathcal{I}_1\left(A\right)$, we obtain \eqref{eq:case1-bound} from \eqref{spd1}.
		
		\medskip
		
		\noindent
		\textbf{Case 2.}
		Suppose that $(i,j)\in\mathcal{I}_2\left(A\right)$.
		Then
		$
		|r_i-r_j|
		=
		\left(a_{ii}-a_{jj}\right)^2
		=
		0,
		$
		and \eqref{eq:phi-norm} reduces to
		\begin{equation}\label{eq:case2}
			\left\|\Phi(A^2)-\Phi\left(A\right)^2\right\|
			=
			r_i
			+
			\beta|\alpha_2|
			-
			\beta^2|a_{ij}|^2
			=
			f(\beta).
		\end{equation}
		Since
		$
		0\le\beta\le2\sqrt{p(1-p)}
		$
		for some
		$
		0\le p\le1,
		$
		and
		$
		2\sqrt{p(1-p)}
		\le1,
		$
		with equality when
		$
		p=\frac12,
		$
		the largest admissible interval for $\beta$ is $[0,1]$. Applying \eqref{eq:intro-bhatia-davis} to \eqref{eq:case2} then gives
		\begin{equation}\label{eq:bhat2}
			\operatorname{spd}\left(A\right)^2
			\ge
			4f(\beta).
		\end{equation}
		The function $f$ attains its maximum at
		$
		\beta^*
		=
		\frac{|\alpha_2|}
		{2|a_{ij}|^2},
		$
		provided that $a_{ij}\neq0$ and
		$
		\beta^*\le1.
		$
		Otherwise, the maximum of $f$ on $[0,1]$ is attained at $\beta=1$. Maximizing over $(i,j)\in\mathcal{I}_2\left(A\right)$, we obtain \eqref{eq:case2-bound} from \eqref{eq:bhat2}.
		\medskip
		
		\noindent
		\textbf{Case 3.} Suppose that $(i,j)\in\mathcal{I}_3\left(A\right)$.
		Choose
		\begin{equation*}
			p^*
			=
			\frac{1}{2}
			+
			\frac{\left(a_{ii}-a_{jj}\right)^2}
			{2\left(r_i-r_j\right)}.
		\end{equation*}
		The assumption of this case implies that $0<p^*<1$. Moreover,
		\begin{equation*}
			2\sqrt{p^*\left(1-p^*\right)}
			=
			\sqrt{
				1-
				\frac{\left(a_{ii}-a_{jj}\right)^4}
				{\left(r_i-r_j\right)^2}
			}.
		\end{equation*}
		Substituting $p=p^*$ into \eqref{eq:phi-norm}, we obtain
		\begin{equation}\label{eq:case3}
			\begin{aligned}
				\left\|
				\Phi\left(A^2\right)-\Phi\left(A\right)^2
				\right\|
				={}
				\frac{r_i+r_j}{2}
				+
				\frac{3}{4}
				\left(a_{ii}-a_{jj}\right)^2
				-
				\frac{\left(a_{ii}-a_{jj}\right)^6}
				{4\left(r_i-r_j\right)^2}
				+
				\beta\left|\alpha_3\right|
				-
				\beta^2\left|a_{ij}\right|^2
				=f\left(\beta\right)~\text{(say)}.
			\end{aligned}
		\end{equation}
		Inequality \eqref{eq:intro-bhatia-davis} together with \eqref{eq:case3} yields
		\begin{equation*}
			\operatorname{spd}\left(A\right)^2
			\geq
			4f\left(\beta\right).
		\end{equation*}
		The function $f$ attains its maximum at
		$
		\beta^*
		=
		\frac{|\alpha_3|}
		{2|a_{ij}|^2},
		$
		provided that $a_{ij}\neq0$ and
		$
		\beta^*\le\beta_3.
		$
		Otherwise, the maximum of $f$ on $[0,\beta_3]$ is attained at $\beta=\beta_3$. It follows that
		\begin{equation*}
			\operatorname{spd}\left(A\right)^2
			\ge
			4\max_{(i,j)\in\mathcal{I}_3\left(A\right)}s_{ij}.
		\end{equation*}
		On the other hand, choosing $p=1$ in \eqref{eq:phi-map} gives
		$\beta=0$, and hence
		\begin{equation*}
			\left\|
			\Phi\left(A^2\right)-\Phi\left(A\right)^2
			\right\|
			=
			r_i.
		\end{equation*}
		Therefore, once again by \eqref{eq:intro-bhatia-davis},
		\begin{equation*}
			\operatorname{spd}\left(A\right)^2
			\geq
			4\max_i r_i.
		\end{equation*}
		Together, these two estimates give \eqref{eq:case3-bound}.
		
	\end{proof}
	Note that for Hermitian matrices, Theorem~\ref{thm3} provides
	improvements over the Bhatia--Sharma bounds \eqref{eq:bound} and
	\eqref{eq:reverse}. For pairs in $\mathcal{I}_1\left(A\right)$, since
	$g_{ij}^{(1)}\left(A\right)\geq 0$, the bound
	\eqref{eq:case1-bound} improves the Bhatia--Sharma bound
	\eqref{eq:bound}. Likewise, for pairs in $\mathcal{I}_2\left(A\right)$ and
	$\mathcal{I}_3\left(A\right)$, the bounds
	\eqref{eq:case2-bound} and \eqref{eq:case3-bound}, respectively,
	improve the corresponding Bhatia--Sharma bound
	\eqref{eq:reverse}.

We next derive lower bounds for $\Delta\left( A\right) $ that are valid for arbitrary
complex matrices and refine the corresponding Bhatia--Sharma bounds
in \eqref{eq:bound} and \eqref{eq:reverse}.
	
	\begin{theorem}\label{thm:arbitrary-full}
		Let $A=\left(a_{ij}\right)\in \mathbb{M}_n\left(\mathbb{C}\right)$ be
		arbitrary. Then the following assertions hold.
		
		\begin{enumerate}[label=\textnormal{(\roman*)}]
			
			\item
			If $\mathcal{I}_1\left(A\right)\neq\varnothing$, then
			\begin{equation}\label{eq:arb-case1-bound}
				\Delta\left(A\right)^2
				\geq
				\max_{(i,j)\in\mathcal{I}_1\left(A\right)}
				\left\{
				\frac{r_i+r_j}{2}
				+
				\frac{\left|a_{ii}-a_{jj}\right|^2}{4}
				+
				\frac{\left(r_i-r_j\right)^2}
				{4\left|a_{ii}-a_{jj}\right|^2}
				+
				g_{ij}^{(4)}\left(A\right)
				\right\},
			\end{equation}
			where
			\begin{equation*}
				g_{ij}^{(4)}\left(A\right)
				=
				\begin{cases}
					\dfrac{\left|\alpha_4\right|^2}
					{\left|a_{ij}+a_{ji}\right|^2},
					&
					a_{ij}+a_{ji}\neq0
					\text{ and }
					\left|\alpha_4\right|
					\leq
					\beta_4\left|a_{ij}+a_{ji}\right|^2,
					\\[3mm]
					2\beta_4\left|\alpha_4\right|
					-
					\beta_4^2\left|a_{ij}+a_{ji}\right|^2,
					&
					\text{otherwise},
				\end{cases}
			\end{equation*}
			with
			\begin{equation*}
				\alpha_4
				=
				\operatorname{Re}\left[
				\sum_{k=1}^n\overline{a_{ki}}a_{kj}
				-
				\left(
				\frac{a_{ii}+a_{jj}}{2}
				+
				\frac{r_i-r_j}{2\left|a_{ii}-a_{jj}\right|^2}\left(a_{ii}-a_{jj}\right)
				\right)
				\overline{(a_{ij}+a_{ji})}
				\right],
			\end{equation*}
			\begin{equation*}
				\beta_4
				=
				\frac{
					\sqrt{
						\left|a_{ii}-a_{jj}\right|^4
						-
						\left(r_i-r_j\right)^2
					}
				}
				{2\left|a_{ii}-a_{jj}\right|^2}.
			\end{equation*}
			
			\item
			If $\mathcal{I}_2\left(A\right)\neq\varnothing$, then
			\begin{equation}\label{eq:arb-case2-bound}
				\Delta\left(A\right)^2
				\geq
				\max_{(i,j)\in\mathcal{I}_2\left(A\right)}\left\{
				r_i
				+
				g_{ij}^{(5)}\left(A\right)
				\right\},
			\end{equation}
			where
			\begin{equation*}
				g_{ij}^{(5)}\left(A\right)
				=
				\begin{cases}
					\dfrac{\left|\alpha_5\right|^2}
					{\left|a_{ij}+a_{ji}\right|^2},
					&
					a_{ij}+a_{ji}\neq0
					\text{ and }
					\left|\alpha_5\right|
					\leq
					\dfrac12\left|a_{ij}+a_{ji}\right|^2,
					\\[3mm]
					\left|\alpha_5\right|
					-
					\dfrac14\left|a_{ij}+a_{ji}\right|^2,
					&
					\text{otherwise},
				\end{cases}
			\end{equation*}
			with
			\begin{equation*}
				\alpha_5
				=
				\operatorname{Re}\left[
				\sum_{k=1}^n\overline{a_{ki}}a_{kj}
				-
				\frac{a_{ii}+a_{jj}}{2}\overline{(a_{ij}+a_{ji})}
				\right].
			\end{equation*}
			
			\item
			If $\mathcal{I}_3\left(A\right)\neq\varnothing$, then
			\begin{equation}\label{eq:arb-case3-bound}
				\Delta\left(A\right)^2
				\geq
				\max\left\{
				\max_{1\leq k\leq n}r_k,\,
				\max_{(i,j)\in\mathcal{I}_3\left(A\right)}s_{ij}
				\right\},
			\end{equation}
			where
			\begin{equation*}
				s_{ij}
				=
				\frac{r_i+r_j}{2}
				+
				\frac{3}{4}
				\left|a_{ii}-a_{jj}\right|^2
				-
				\frac{\left|a_{ii}-a_{jj}\right|^6}
				{4\left(r_i-r_j\right)^2}
				+
				g_{ij}^{(6)}\left(A\right),
			\end{equation*}
			and
			\begin{equation*}
				g_{ij}^{(6)}\left(A\right)
				=
				\begin{cases}
					\dfrac{\left|\alpha_6\right|^2}
					{\left|a_{ij}+a_{ji}\right|^2},
					&
					a_{ij}+a_{ji}\neq0
					\text{ and }
					\left|\alpha_6\right|
					\leq
					\beta_6\left|a_{ij}+a_{ji}\right|^2,
					\\[3mm]
					2\beta_6\left|\alpha_6\right|
					-
					\beta_6^2\left|a_{ij}+a_{ji}\right|^2,
					&
					\text{otherwise},
				\end{cases}
			\end{equation*}
			with
			\begin{equation*}
				\alpha_6
				=
				\operatorname{Re}\left[
				\sum_{k=1}^n\overline{a_{ki}}a_{kj}
				-
				\left(
				\frac{a_{ii}+a_{jj}}{2}
				+
				\frac{\left|a_{ii}-a_{jj}\right|^2}{2\left(r_i-r_j\right)}\left(a_{ii}-a_{jj}\right)
				\right)
				\overline{(a_{ij}+a_{ji})}
				\right],
			\end{equation*}
			\begin{equation*}
				\beta_6
				=
				\frac12\sqrt{
					1-
					\frac{\left|a_{ii}-a_{jj}\right|^4}
					{\left(r_i-r_j\right)^2}
				}.
			\end{equation*}
			
		\end{enumerate}
	\end{theorem}
	
	\begin{proof}
	Fix $i,j\in\{1,\ldots,n\}$ with $i\neq j$, and let $0\leq p\leq1$.
	For $X=(x_{kl})\in\mathbb{M}_n(\mathbb{C})$, define
	$\varphi:\mathbb{M}_n(\mathbb{C})\rightarrow\mathbb{C}$ by
	\begin{equation*}
		\varphi(X)
		=
		px_{ii}+(1-p)x_{jj}
		+
		\frac{\beta}{2}(x_{ij}+x_{ji}),
		\qquad
		|\beta|\leq2\sqrt{p(1-p)}.
	\end{equation*}
	Then $\varphi$ is a positive unital linear functional. Applying
	$\varphi$ to the fixed matrix $A$ and to $A^*A$, a direct computation
	gives
		\begin{equation*}
			\varphi\left(A^*A\right)-\left|\varphi\left(A\right)\right|^2
			=
			pr_i+\left(1-p\right)r_j
			+
			p\left(1-p\right)
			\left|a_{ii}-a_{jj}\right|^2
			+
			\beta\,t_{ij}(p)
			-
			\frac{\beta^2}{4}\left|a_{ij}+a_{ji}\right|^2,
		\end{equation*}
		where
		\begin{equation*}
			t_{ij}(p)
			=
			\operatorname{Re}\left[
			\sum_{k=1}^n\overline{a_{ki}}a_{kj}
			-
			\left(pa_{ii}+(1-p)a_{jj}\right)\overline{(a_{ij}+a_{ji})}
			\right].
		\end{equation*}
		By the Bhatia--Sharma inequality \eqref{eq:intro-bhatia-sharma},
		\begin{equation*}
			\Delta\left(A\right)^2\geq\varphi(A^*A)-\left|\varphi\left(A\right)\right|^2.
		\end{equation*}
		Taking $p=p^*$ as in Theorem~\ref{thm3}, namely
		$p^*=\tfrac12+\tfrac{r_i-r_j}{2|a_{ii}-a_{jj}|^2}$ on
		$\mathcal{I}_1\left(A\right)$, $p^*=\tfrac12$ on $\mathcal{I}_2\left(A\right)$, and
		$p^*=\tfrac12+\tfrac{|a_{ii}-a_{jj}|^2}{2(r_i-r_j)}$ on
		$\mathcal{I}_3\left(A\right)$, and optimizing over $\beta$ as in the proof of
		Theorem~\ref{thm3}, gives $g_{ij}^{(4)}\left(A\right)$ and $g_{ij}^{(5)}\left(A\right)$,
		so maximizing over $\mathcal{I}_1\left(A\right)$ and $\mathcal{I}_2\left(A\right)$
		yields \eqref{eq:arb-case1-bound} and \eqref{eq:arb-case2-bound}.
		On $\mathcal{I}_3\left(A\right)$, the same choice of $p^*$ gives
		\begin{equation*}
			\varphi(A^*A)-|\varphi\left(A\right)|^2
			=
			\frac{r_i+r_j}{2}
			+
			\frac{3}{4}|a_{ii}-a_{jj}|^2
			-
			\frac{|a_{ii}-a_{jj}|^6}{4(r_i-r_j)^2}
			+
			\beta\alpha_6
			-
			\frac{\beta^2}{4}|a_{ij}+a_{ji}|^2,
		\end{equation*}
		where $|\beta|\leq2\beta_6$. Choosing the sign of $\beta$ to agree
		with that of $\alpha_6$, and then writing $|\beta|=2u$, reduces the
		last two terms to
		$2u|\alpha_6|-u^2|a_{ij}+a_{ji}|^2$, where $0\leq u\leq\beta_6$.
		This concave quadratic is maximized at
		$u=|\alpha_6|/|a_{ij}+a_{ji}|^2$ when
		$a_{ij}+a_{ji}\neq0$ and this point belongs to $[0,\beta_6]$;
		otherwise, its maximum is attained at $u=\beta_6$. This gives
		$g_{ij}^{(6)}\left(A\right)$ and the second term in \eqref{eq:arb-case3-bound}.
		On the other hand, taking $p=1$ and $\beta=0$ gives
		$\varphi(A^*A)-|\varphi\left(A\right)|^2=r_i$.
		Combining these two estimates yields \eqref{eq:arb-case3-bound}.
	\end{proof}
	
	For arbitrary matrices, Theorem~\ref{thm:arbitrary-full} similarly
	improves the Bhatia--Sharma bounds \eqref{eq:bound} and
	\eqref{eq:reverse}. For pairs in $\mathcal{I}_1\left(A\right)$, since
	$g_{ij}^{(4)}\left(A\right)\geq0$, the bound \eqref{eq:arb-case1-bound} improves
	\eqref{eq:bound}. Similarly, for pairs in $\mathcal{I}_2\left(A\right)$ and
	$\mathcal{I}_3\left(A\right)$, the bounds \eqref{eq:arb-case2-bound} and
	\eqref{eq:arb-case3-bound}, respectively, improve \eqref{eq:reverse}.
	Moreover, Theorem~\ref{thm:arbitrary-full} coincides exactly with
	Theorem~\ref{thm3} for real symmetric matrices, while in general the
	two theorems are independent of one another, as illustrated in
	Example~\ref{ex:hermitian-A123}.
	
	The next theorem, obtained using another positive unital linear
	functional, gives an independent lower bound for $\Delta\left(A\right)$, valid
	for arbitrary matrices.
	\begin{theorem}\label{thm:arbitrary-new-bound}
		Let $A=\left(a_{ij}\right)\in \mathbb{M}_n\left(\mathbb{C}\right)$ be an arbitrary complex matrix. Then
		\begin{equation}\label{eq:arbitrary-main}
			\Delta\left(A\right)^2
			\geq
			\max_{1\leq i<j\leq n}
			\left\{
			b_{ij}\left(A\right)+g_{ij}^{(7)}\left(A\right)
			\right\},
		\end{equation}
		where
		\begin{equation*}
			b_{ij}\left(A\right)
			=
			\frac{\operatorname{tr}\left(A^*A\right)}{2n}
			+
			\frac{1}{4}
			\left(
			\sum_{k=1}^{n}|a_{ki}|^2
			+
			\sum_{k=1}^{n}|a_{kj}|^2
			\right)
			-
			\left|
			\frac{\operatorname{tr}\left(A\right)}{2n}
			+
			\frac{a_{ii}+a_{jj}}{4}
			\right|^2,
		\end{equation*}
		and
		\begin{equation*}
			g_{ij}^{(7)}\left(A\right)=
			\begin{cases}
				\dfrac{\alpha_7^{\,2}}{4\,\beta_7},
				&
				\beta_7>0,\;
				\left|\alpha_7\right|
				\leq
				\dfrac{n+2}{n}\,\beta_7,
				\\[4mm]
				\dfrac{n+2}{2n}\left|\alpha_7\right|
				-
				\dfrac{(n+2)^2}{4n^2}\,\beta_7,
				&
				\text{otherwise},
			\end{cases}
		\end{equation*}
		with
		\begin{equation*}
			\alpha_7
			=
			\operatorname{Re}
			\left[
			\sum_{k=1}^{n}
			\overline{a_{ki}}a_{kj}
			-
			\left(
			\frac{\overline{\operatorname{tr}\left(A\right)}}{2n}
			+
			\frac{\overline{a_{ii}+a_{jj}}}{4}
			\right)
			\left(a_{ij}+a_{ji}\right)
			\right],
			\qquad
			\beta_7
			=
			\frac{\left|a_{ij}+a_{ji}\right|^2}{4}.
		\end{equation*}
	\end{theorem}
	\begin{proof}
	Fix $1\leq i<j\leq n$. For
	$X=(x_{kl})\in\mathbb{M}_n(\mathbb{C})$, define
	$\varphi:\mathbb{M}_n(\mathbb{C})\rightarrow\mathbb{C}$ by
	\begin{equation*}
		\varphi(X)
		=
		\frac{\operatorname{tr}(X)}{2n}
		+
		\frac{x_{ii}+x_{jj}}{4}
		+
		\frac{\beta}{2}(x_{ij}+x_{ji}),
		\qquad
		\beta\in\mathbb{R},
		\qquad
		|\beta|\leq\frac{n+2}{2n}.
	\end{equation*}
	Then $\varphi$ is a positive unital linear functional. Applying
	$\varphi$ to the fixed matrix $A$ and to $A^*A$, a direct computation
	gives
		\begin{equation}\label{eq:arbitrary-functional-difference}
			\varphi\left(A^*A\right)-\left|\varphi\left(A\right)\right|^2
			=
			b_{ij}\left(A\right)+\beta\,\alpha_7-\beta^2\,\beta_7
			=
			f\left(\beta\right)~\text{(say)}.
		\end{equation}
		The Bhatia--Sharma inequality \eqref{eq:intro-bhatia-sharma}, applied to \eqref{eq:arbitrary-functional-difference}, gives
		\begin{equation}\label{eq:arbitrary-delta}
			\Delta\left(A\right)^2\geq f\left(\beta\right).
		\end{equation}
		The function $f$ attains its maximum at $\beta^*=\alpha_7/(2\beta_7)$,
		provided that $\beta_7>0$ and $\left|\beta^*\right|\le(n+2)/(2n)$.
		If $\alpha_7=0$, the maximum is attained at $\beta=0$.
		Otherwise, the maximum of $f$ on
		$\left[-(n+2)/(2n),(n+2)/(2n)\right]$
		is attained at $\beta=(n+2)/(2n)\cdot\alpha_7/|\alpha_7|$.
		In every case, $\max_\beta f(\beta)=b_{ij}\left(A\right)+g_{ij}^{(7)}\left(A\right)$, so \eqref{eq:arbitrary-delta} gives $\Delta\left(A\right)^2\geq b_{ij}\left(A\right)+g_{ij}^{(7)}\left(A\right)$.
		Maximizing over $1\leq i<j\leq n$ yields \eqref{eq:arbitrary-main}.
	\end{proof}
	For arbitrary $n\times n$ complex matrices, the following lower
	bound for $\Delta\left(A\right)$, under suitable conditions, improves
	the bounds in \eqref{eq:intro-barnes} and \eqref{eq:trace-bound}.
	
	\begin{theorem}\label{thm:arbitrary-matrix}
		Let $A=(a_{ij})\in \mathbb{M}_n\left(\mathbb{C}\right)$ be arbitrary,
		and, for $1\leq i,j\leq n$, define
		\begin{equation*}
			\alpha_8=
			\frac{\operatorname{tr}\left(A^*A\right)}{n}
			-
			\frac{1}{2}
			\left(
			\sum_{k=1}^{n}\left|a_{ki}\right|^2
			+
			\sum_{k=1}^{n}\left|a_{kj}\right|^2
			\right)
			-
			\operatorname{Re}
			\left(
			\frac{\operatorname{tr}\left(A\right)}{n}
			\overline{\left(a_{ii}+a_{jj}\right)}
			\right)
			+
			\frac{1}{2}
			\left|a_{ii}+a_{jj}\right|^2,
		\end{equation*}
		and
		\begin{equation*}
			\beta_8=
			\left|
			\frac{\operatorname{tr}\left(A\right)}{n}
			-
			\frac{a_{ii}+a_{jj}}{2}
			\right|^2.
		\end{equation*}
		Then
		\begin{equation}\label{eq:arbitrary-complete}
			4\Delta\left(A\right)^2
			\geq
			\max_{1\leq i,j\leq n}\left\{h_{ij}\left(A\right)+g_{ij}^{(8)}\left(A\right)\right\},
		\end{equation}
		where
		\begin{equation*}
			g_{ij}^{(8)}\left(A\right)=
			\begin{cases}
				0,
				& \beta_8>0 \text{ and } \alpha_8\leq0,\\[1mm]
				\dfrac{\alpha_8^2}{\beta_8},
				& \beta_8>0 \text{ and }
				0<\alpha_8<2\beta_8,\\[3mm]
				4\left(\alpha_8-\beta_8\right),
				& \beta_8>0 \text{ and }
				\alpha_8\geq2\beta_8,\\[1mm]
				4\max\left\{\alpha_8,0\right\},
				& \beta_8=0.
			\end{cases}
		\end{equation*}
	\end{theorem}
	
	\begin{proof}
		Fix $i,j\in\{1,\ldots,n\}$. For
		$X=(x_{kl})\in\mathbb{M}_n(\mathbb{C})$, define
		$\varphi:\mathbb{M}_n(\mathbb{C})\rightarrow\mathbb{C}$ by
		\begin{equation*}
			\varphi(X)
			=
			p\frac{\operatorname{tr}(X)}{n}
			+
			\frac{1-p}{2}
			\left(x_{ii}+x_{jj}\right),
			\qquad
			0\leq p\leq1.
		\end{equation*}
		Then $\varphi$ is a positive unital linear functional. Applying
		$\varphi$ to the fixed matrix $A$ and to $A^*A$, a direct computation
		gives
		\begin{equation}
			\label{eq:arbitrary-matrix-functional-difference}
			\varphi\left(A^*A\right)
			-
			\left|\varphi\left(A\right)\right|^2
			=
			\frac{h_{ij}\left(A\right)}{4}
			+
			\alpha_8\,p
			-
			\beta_8\,p^2
			=f\left(p\right)~\text{(say)}.
		\end{equation}
		The Bhatia--Sharma inequality \eqref{eq:intro-bhatia-sharma}, combined with \eqref{eq:arbitrary-matrix-functional-difference}, gives
		\begin{equation}
			\label{eq:arbitrary-matrix-delta}
			\Delta\left(A\right)^2\geq f\left(p\right).
		\end{equation}
		The function $f$ is a concave quadratic in $p$ whenever $\beta_8>0$, attaining its unconstrained maximum at $p^*=\alpha_8/(2\beta_8)$,
		provided that $\beta_8>0$ and $0\leq p^*\leq1$. Otherwise, the maximum of $f$ on $[0,1]$ is attained at the endpoint $p=0$ if $\alpha_8\leq0$, and at $p=1$ if $\alpha_8\geq2\beta_8$ or $\beta_8=0$ with $\alpha_8>0$. Since this holds for every $1\leq i,j\leq n$, \eqref{eq:arbitrary-matrix-delta} gives $\Delta\left(A\right)^2\geq\left(h_{ij}\left(A\right)+g_{ij}^{(8)}\left(A\right)\right)/4$, and maximizing over all such pairs yields \eqref{eq:arbitrary-complete}.
	\end{proof}
	
	\begin{remark}
		When $\beta_8>0$ and $0<p^*<1$, the function $f$ attains its maximum over $[0,1]$ at the interior point $p^*=\alpha_8/(2\beta_8)$. Consequently,
		\begin{equation*}
			f\left(p^*\right)\geq f\left(0\right)
			\quad\text{and}\quad
			f\left(p^*\right)\geq f\left(1\right).
		\end{equation*}
		For normal matrices, the choice $p=0$ gives the
		Barnes--Hoffman bound \eqref{eq:intro-barnes}. For Hermitian
		matrices, the choice $p=1$, together with
		$4\Delta\left(A\right)^2=\operatorname{spd}\left(A\right)^2$, gives the
		Wolkowicz--Styan trace bound \eqref{eq:trace-bound}. Consequently,
		\eqref{eq:arbitrary-complete} refines the corresponding endpoint
		bounds.
	\end{remark}
	
	For Hermitian matrices, we obtain a bound involving trace quantities
	that strengthens the Wolkowicz--Styan bound \eqref{eq:trace-bound}.
	
	\begin{theorem}\label{thmij}
		Let $A=\left(a_{ij}\right)\in \mathbb{M}_n\left(\mathbb{C}\right)$ be Hermitian. Then
		\begin{equation}\label{eq:mainbound}
			\operatorname{spd}\left(A\right)^2
			\ge
			\max_{i\neq j}
			\left\{
			4\left(
			\frac{\operatorname{tr}\left(A^2\right)}{n}
			-
			\left(
			\frac{\operatorname{tr}\left(A\right)}{n}
			\right)^2
			\right)
			+
			g_{ij}^{(9)}\left(A\right)
			\right\}.
		\end{equation}
		where
		\begin{equation*}
			g_{ij}^{(9)}\left(A\right)=
			\begin{cases}
				\dfrac{m_{ij}^{\,2}}
				{\left(a_{ii}-a_{jj}\right)^2},
				&
				a_{ii}\neq a_{jj},
				\;
				\left|m_{ij}\right|
				\le
				\dfrac{2\left(a_{ii}-a_{jj}\right)^2}{n},
				\\[4mm]
				\dfrac{4\left|m_{ij}\right|}{n}
				-
				\dfrac{4\left(a_{ii}-a_{jj}\right)^2}{n^2},
				&
				\text{otherwise},
			\end{cases}
		\end{equation*}
		with
		\begin{equation*}
			m_{ij}
			=
			r_i-r_j
			+
			\left(a_{ii}-a_{jj}\right)
			\left(
			a_{ii}+a_{jj}
			-
			\frac{2\operatorname{tr}\left(A\right)}{n}
			\right).
		\end{equation*}
	\end{theorem}
	
	\begin{proof}
		Fix $i,j\in\{1,\ldots,n\}$ with $i\neq j$. For
		$X=(x_{kl})\in\mathbb{M}_n(\mathbb{C})$, define
		$\Phi:\mathbb{M}_n(\mathbb{C})\rightarrow
		\mathbb{M}_2(\mathbb{C})$ by
		\begin{equation*}
			\Phi(X)
			=
			\begin{bmatrix}
				\dfrac{\operatorname{tr}(X)}{n}
				&
				\dfrac{\beta}{2}(x_{ii}-x_{jj})
				\\[2mm]
				\dfrac{\beta}{2}(x_{ii}-x_{jj})
				&
				\dfrac{\operatorname{tr}(X)}{n}
			\end{bmatrix},
			\qquad
			0\leq\beta\leq\frac{2}{n}.
		\end{equation*}
		Then $\Phi$ is a positive unital linear map. Applying $\Phi$ to the
		fixed Hermitian matrix $A$ and to $A^2$, a direct computation gives
		\begin{equation}\label{eq:key}
			\left\|
			\Phi\left(A^2\right)
			-
			\Phi\left(A\right)^2
			\right\|
			=
			\frac{\operatorname{tr}\left(A^2\right)}{n}
			-
			\left(
			\frac{\operatorname{tr}\left(A\right)}{n}
			\right)^2
			+
			\frac{\beta}{2}\left|m_{ij}\right|
			-
			\frac{\beta^2}{4}
			\left(a_{ii}-a_{jj}\right)^2
			=f\left(\beta\right)~\text{(say)}.
		\end{equation}
		Inequality \eqref{eq:intro-bhatia-davis} applied to \eqref{eq:key} gives
		\begin{equation}\label{bhat}
			\operatorname{spd}\left(A\right)^2
			\ge
			4f\left(\beta\right).
		\end{equation}
		The function $f$ attains its maximum at
		$\beta^*=\left|m_{ij}\right|/\left(a_{ii}-a_{jj}\right)^2$,
		provided that $a_{ii}\neq a_{jj}$ and $\beta^*\le2/n$.
		Otherwise, the maximum of $f$ on $\left[0,2/n\right]$
		is attained at $\beta=2/n$. Substituting into \eqref{bhat} gives
		\eqref{eq:mainbound}.
	\end{proof}
	
	Since $g_{ij}^{(9)}\left(A\right)\geq 0$ for all $i\neq j$,
	Theorem~\ref{thmij} improves the Wolkowicz--Styan trace bound
	\eqref{eq:trace-bound} for Hermitian matrices.
	\begin{example}\label{ex:hermitian-A123}
		Consider the following three Hermitian matrices:
		\begin{equation*}
			A_1=
			\begin{pmatrix}
				1 & 7-6i & 7+8i\\
				7+6i & 8 & 5i\\
				7-8i & -5i & -8
			\end{pmatrix},
			\qquad
			A_2=
			\begin{pmatrix}
				-2 & 8+8i & -8-8i\\
				8-8i & -7 & 1-8i\\
				-8+8i & 1+8i & 6
			\end{pmatrix},
		\end{equation*}
		\begin{equation*}
			\hspace{-9cm}	A_3=
			\begin{pmatrix}
				-7 & -8 & -6\\
				-8 & 8 & 5\\
				-6 & 5 & -8
			\end{pmatrix}.
		\end{equation*}
		The eigenvalues of $A_1$, $A_2$, $A_3$, correct to two decimal
		places, are $\{-15.09,-2.39,18.48\}$, 
		\\
		$\{-20.45,-0.24,17.69\}$,
		and $\{-13.73,-7.03,13.75\}$, respectively.\\
		For brevity, we write ``Thm'' for ``Theorem'' in all subsequent tables.
		\begin{table}[ht]
			\centering
			\begin{tabular}{|c|ccccccccc|}
				\hline
				Matrix
				& $\operatorname{spd}\left(A\right)$
				& \eqref{eq:intro-barnes}
				& \eqref{eq:bound},\eqref{eq:reverse}
				& \eqref{eq:trace-bound}
				& Thm~\ref{thm3}
				& Thm~\ref{thm:arbitrary-full}
				& Thm~\ref{thm:arbitrary-new-bound}
				& Thm~\ref{thm:arbitrary-matrix}
				& Thm~\ref{thmij}
				\\
				\hline
				$A_1$ & $33.57$ & $27.44$ & $28.24$ & $27.68$ & $32.87$ & $28.99$ & $28.82$ & $28.14$ & $28.00$ \\
				$A_2$ & $38.13$ & $31.02$ & $32.00$ & $31.16$ & $34.54$ & $38.07$ & $37.13$ & $32.00$ & $31.57$ \\
				$A_3$ & $27.48$ & $24.56$ & $24.57$ & $23.40$ & $24.97$ & $24.97$ & $26.20$ & $24.56$ & $24.26$ \\
				\hline
			\end{tabular}
			\caption{Comparison of lower bounds for the spread of $A_1,A_2,A_3$.}
			\label{tab:hermitian-A123}
		\end{table}
		
		The numerical results in Table~\ref{tab:hermitian-A123} demonstrate the
		effectiveness of our theorems when specialized to Hermitian matrices in
		several respects. Theorems~\ref{thm3} and~\ref{thm:arbitrary-full} provide strictly sharper lower bounds than the Bhatia--Sharma bounds given in \eqref{eq:bound} and \eqref{eq:reverse} for all the Hermitian matrices considered. Moreover, Theorems~\ref{thm3} and~\ref{thm:arbitrary-full}
		are independent of one another: each gives the sharper bound for at
		least one of the considered matrices, while for real symmetric
		matrices the two coincide exactly. Theorem~\ref{thmij} improves the
		Wolkowicz--Styan trace bound \eqref{eq:trace-bound}. For Hermitian matrices,
		Theorem~\ref{thm:arbitrary-matrix} is at least as strong as both the
		Barnes--Hoffman bound \eqref{eq:intro-barnes} and the trace bound
		\eqref{eq:trace-bound}, since these correspond to its endpoint choices.
		Theorem~\ref{thm:arbitrary-new-bound} is independent of these bounds and
		provides the strongest estimate among the displayed results for $A_3$.
	\end{example}
	
	\begin{example}\label{ex:arbitrary-independence}
		Consider the following three matrices, none of which is Hermitian:
		\begin{equation*}
			B_1=
			\begin{pmatrix}
				16 & -17 & -17\\
				-15 & -1 & -12\\
				14 & 13 & 4
			\end{pmatrix},
			\quad
			B_2=
			\begin{pmatrix}
				-12+14i & 7+8i & -11-3i\\
				11 & 9+15i & 1-9i\\
				-1+7i & 7-12i & 6-6i
			\end{pmatrix},
		\end{equation*}
		and
		\begin{equation*}
			\hspace{-5cm}	B_3=
			\begin{pmatrix}
				1+12i & -3-3i & -15+15i\\
				-11+5i & -11+3i & 17+15i\\
				-14+5i & 9+4i & 12+14i
			\end{pmatrix}.
		\end{equation*}

		\begin{table}[ht]
			\centering
			\begin{tabular}{|c|ccccc|}
				\hline
				Matrix
				& $\Delta\left(A\right)$
				& \eqref{eq:bound},\eqref{eq:reverse}
				& Thm~\ref{thm:arbitrary-full}
				& Thm~\ref{thm:arbitrary-new-bound}
				& Thm~\ref{thm:arbitrary-matrix}
				\\
				\hline
				$B_1$ & $28.36$ & $22.65$ & $23.01$ & $27.69$ & $22.62$ \\
				$B_2$ & $22.90$ & $19.40$ & $19.79$ & $20.10$ & $20.25$ \\
				$B_3$ & $36.29$ & $31.05$ & $33.49$ & $26.06$ & $31.05$ \\
				\hline
			\end{tabular}
			\caption{Comparison of lower bounds for $\Delta\left( B_1\right) $, $\Delta\left( B_2\right) $, $\Delta\left( B_3\right) $.}
			\label{tab:arbitrary-independence}
		\end{table}
		
		Table~\ref{tab:arbitrary-independence} presents the numerical values of $\Delta\left(A\right)$,  computed from $\Delta\left(A\right)=\inf_{z\in\mathbb{C}}\|A-zI_n\|$, together with the lower bounds obtained from
		Theorems~\ref{thm:arbitrary-full},
		\ref{thm:arbitrary-new-bound}, and
		\ref{thm:arbitrary-matrix}, and the corresponding Bhatia--Sharma
		bounds in \eqref{eq:bound} and \eqref{eq:reverse}. The three new bounds are mutually independent: Theorem~\ref{thm:arbitrary-new-bound} gives the strongest bound for
		$B_1$, Theorem~\ref{thm:arbitrary-matrix} gives the strongest bound
		for $B_2$, and Theorem~\ref{thm:arbitrary-full} gives the strongest
		bound for $B_3$. Thus, none of these bounds dominates the other two. Moreover, for each of the three matrices, the bound in
		Theorem~\ref{thm:arbitrary-full} is sharper than the corresponding
		Bhatia--Sharma bound given by either \eqref{eq:bound} or
		\eqref{eq:reverse}.
	\end{example}
	
	\section{Applications to Signless Laplacian Spreads of Graphs}
	Let $G=(V,E)$ be a connected graph of order $n$ with $m$ edges. Let
	$A\left(G\right)$ and $D\left(G\right)$ denote the adjacency matrix and the diagonal matrix
	of vertex degrees of $G$, respectively. The signless Laplacian matrix
	of $G$ is defined by
	\begin{equation*}
		Q\left(G\right)=D\left(G\right)+A\left(G\right).
	\end{equation*}
	Since $Q\left(G\right)$ is a real symmetric matrix, its eigenvalues may be
	arranged as $q_1\ge q_2\ge\cdots\ge q_n$. The signless Laplacian
	spread of $G$ is defined by
	\begin{equation*}
		\operatorname{spd}\left(Q\left(G\right)\right)=q_1-q_n.
	\end{equation*}
	For a vertex $v_i\in V\left(G\right)$, let $d_i$ denote its degree, $N(i)$ its
	neighborhood, and write $v_i\sim v_j$ if $v_i$ and $v_j$ are adjacent
	in $G$, and $v_i\not\sim v_j$ otherwise. Let $c_{ij}=|N(i)\cap N(j)|$
	denote the number of common neighbors of $v_i$ and $v_j$. Furthermore,
	let
	\begin{equation*}
		M_1\left(G\right)=\sum_{i=1}^{n}d_i^2
	\end{equation*}
	denote the first Zagreb index of $G$. For further background on the
	signless Laplacian matrix and its spectral properties, we refer the
	reader to \cite{Bapat2014,Cvetkovic2007,Brouwer2012}. The signless Laplacian
	spread has been extensively studied because of its close connections
	with the structural properties of graphs. Various lower and upper
	bounds for $\operatorname{spd}\left(Q\left(G\right)\right)$ have been
	established in terms of graph invariants such as vertex degrees, the
	Zagreb indices, and the number of edges; see, for example,
	\cite{Cvetkovic2007,Andrade2019}. We next recall two
	lower bounds due to Andrade \textit{et al.} \cite{Andrade2019}, which
	will be improved by our subsequent results.
	
	\begin{lemma}[{\cite[Theorem~10]{Andrade2019}}]\label{lem:andrade}
		Let $G$ be a graph of order $n$ with maximum and minimum vertex
		degrees $\Delta$ and $\delta$, respectively. Then
		\begin{equation}
			\label{eq:andrade1}
			\operatorname{spd}\left(Q\left(G\right)\right)\ge\sqrt{(\Delta-\delta)^2+2\Delta+2\delta},
			\qquad\text{if }\Delta-\delta\ge2,
		\end{equation}
		and
		\begin{equation}
			\hspace{-2.8cm}	\label{eq:andrade2}
			\operatorname{spd}\left(Q\left(G\right)\right)\ge2\sqrt{\Delta},
			\qquad\text{if }\Delta-\delta\le1.
		\end{equation}
	\end{lemma}
	
	\begin{lemma}\cite[Theorem~13]{Andrade2019}\label{lem:Qspread-M1}
		Let $G$ be a connected graph with $n\geq 2$ vertices and $m$ edges, and let	$M_1\left(G\right)$ denote its first Zagreb index. Then
		\begin{equation*}
			\operatorname{spd}\left(Q\left(G\right)\right)
			\ge
			\frac{2}{n}
			\sqrt{nM_1\left(G\right)-4m^2+2mn}.
		\end{equation*}
	\end{lemma}
	
	As an application of Theorem~\ref{thm3}, we obtain the following lower bound for $\operatorname{spd}(Q\left(G\right))$ in terms of the vertex degrees and the number of common neighbors.
	
	\begin{corollary}\label{thm-signless}
		Let $G$ be a simple graph with signless Laplacian matrix $Q\left(G\right)$.
		\begin{enumerate}
			\item[(i)] If $d_i\neq d_j$, then
			\begin{equation}\label{didjnot}
				\operatorname{spd}\left(Q\left(G\right)\right)
				\ge
				\sqrt{
					(d_i-d_j)^2+2(d_i+d_j)+1+\gamma_{ij}^{(1)}\left(G\right)
				},
			\end{equation}
			where
			\begin{equation*}
				\gamma_{ij}^{(1)}\left(G\right)=
				\begin{cases}
					4\eta_1c_{ij}, & v_i\not\sim v_j,\\[2mm]
					(c_{ij}-1)^2, & v_i\sim v_j,\ |c_{ij}-1|/2\le\eta_1,\\[2mm]
					4\eta_1(c_{ij}-1)-4\eta_1^2, & \text{otherwise},
				\end{cases}
			\end{equation*}
			with $\eta_1=\sqrt{1-1/(d_i-d_j)^2}$.
			\item[(ii)] If $d_i=d_j$, then
			\begin{equation}\label{aiiajj}
				\operatorname{spd}\left(Q\left(G\right)\right)\ge\sqrt{4d_i+\gamma_{ij}^{(2)}\left(G\right)},
			\end{equation}
			where
			\begin{equation*}
				\gamma_{ij}^{(2)}\left(G\right)=
				\begin{cases}
					4c_{ij}, & v_i\not\sim v_j,\\
					c_{ij}^{2}, & v_i\sim v_j,\ c_{ij}\le2,\\
					4(c_{ij}-1), & v_i\sim v_j,\ c_{ij}\ge2.
				\end{cases}
			\end{equation*}
		\end{enumerate}
	\end{corollary}
	\begin{proof}
		For the signless Laplacian matrix, $q_{ii}=d_i$, $q_{ij}=1$ if
		$v_i\sim v_j$, and $q_{ij}=0$ otherwise. Hence
		$|q_{ii}-q_{jj}|^2=(d_i-d_j)^2$, and
		\begin{equation}\label{eq:q-ri}
			r_i=\sum_{k\neq i}|q_{ik}|^2=d_i.
		\end{equation}
		Also $q_{ik}q_{kj}=1$ if and only if $k$ is adjacent to both $v_i$
		and $v_j$, and is zero otherwise, so
		\begin{equation}\label{eq:q-common-neighbors}
			\sum_{k\neq i,j}q_{ik}q_{kj}=|N(i)\cap N(j)|=c_{ij}.
		\end{equation}
		
		If $d_i\neq d_j$, then by \eqref{eq:q-ri}, $r_i-r_j=d_i-d_j$, so
		\begin{equation*}
			\frac{(r_i-r_j)^2}{(q_{ii}-q_{jj})^4}
			=
			\frac{1}{(d_i-d_j)^2}
			\leq1.
		\end{equation*}
		Thus the condition in Case~1 of Theorem~\ref{thm3} always holds.
		Using \eqref{eq:case1-bound}, together with
		\begin{equation*}
			\beta_1=\sqrt{1-\frac{1}{(d_i-d_j)^2}}=\eta_1,
			\qquad
			\alpha_1=c_{ij}-q_{ij},
		\end{equation*}
		we obtain \eqref{didjnot}.
		
		Likewise, if $d_i=d_j$, then $r_i=r_j=d_i$ and $q_{ii}=q_{jj}$, so
		Case~2 of Theorem~\ref{thm3} applies. Using
		\eqref{eq:case2-bound} with $\alpha_2=\sum_{k\neq i,j}q_{ik}q_{kj}=c_{ij}$
		by \eqref{eq:q-common-neighbors}, we obtain \eqref{aiiajj}.
	\end{proof}
	
	\begin{remark}\label{rem:andrade-both}
		Comparing with Lemma~\ref{lem:andrade}: if $\Delta-\delta\ge2$,
		taking $d_i=\Delta,d_j=\delta$ in \eqref{didjnot} gives
		\begin{equation*}
			\text{spd}\left(Q\left(G\right)\right)
			\ge
			\sqrt{(\Delta-\delta)^2+2\Delta+2\delta+1+\gamma_{ij}^{(1)}\left(G\right)}
			>
			\sqrt{(\Delta-\delta)^2+2\Delta+2\delta},
		\end{equation*}
		since $\gamma_{ij}^{(1)}\left(G\right)\geq0$, a strict improvement over
		\eqref{eq:andrade1}. If $\Delta=\delta$, then $G$ is regular, and
		\eqref{aiiajj} gives
		$\text{spd}\left(Q\left(G\right)\right)\ge\sqrt{4\Delta+\gamma_{ij}^{(2)}\left(G\right)}$,
		a strict improvement over \eqref{eq:andrade2} whenever some
		nonadjacent pair has $c_{ij}\ge1$. If $\Delta-\delta=1$ and $\Delta$ is attained by at least two
		vertices, choose $v_i,v_j$ with $d_i=d_j=\Delta$; then \eqref{aiiajj}
		gives
		\begin{equation*}
			\text{spd}\left(Q\left(G\right)\right)
			\ge
			\sqrt{4\Delta+\gamma_{ij}^{(2)}(G)}
			\ge
			2\sqrt{\Delta},
		\end{equation*}
		with strict improvement when $\gamma_{ij}^{(2)}(G)>0$. Finally, if
		$\Delta$ is attained uniquely, two neighbors $v_i,v_j$ of the
		maximum-degree vertex are nonadjacent and satisfy $c_{ij}\ge1$, so
		\eqref{aiiajj} gives
		\begin{equation*}
			\text{spd}\left(Q\left(G\right)\right)
			\ge
			\sqrt{4\delta+4c_{ij}}
			=
			\sqrt{4\Delta+4(c_{ij}-1)}
			\ge
			2\sqrt{\Delta},
		\end{equation*}
		with strict improvement when $c_{ij}>1$.
	\end{remark}
	
	Applying Theorem~\ref{thmij} to $Q\left(G\right)$, we obtain the following lower bound for the signless Laplacian spread in terms of graph invariants.
	
	\begin{corollary}\label{thm:Q-spread}
		Let $G$ be a simple graph with signless Laplacian matrix $Q\left(G\right)$.
		For $i\neq j$, set
		\begin{equation*}
			\vartheta_{ij}=(d_i-d_j)\left(1+d_i+d_j-\frac{4m}{n}\right)
		\end{equation*}
		and
		\begin{equation*}
			\gamma_{ij}^{(3)}\left(G\right)=
			\begin{cases}
				\dfrac{\vartheta_{ij}^{2}}{(d_i-d_j)^2},
				& d_i\neq d_j \text{ and }
				|\vartheta_{ij}|\leq\dfrac{2(d_i-d_j)^2}{n},\\[3mm]
				\dfrac{4|\vartheta_{ij}|}{n}-\dfrac{4(d_i-d_j)^2}{n^2},
				& \text{otherwise}.
			\end{cases}
		\end{equation*}
		Then
		\begin{equation}\label{eq:q-spd-mij}
			\operatorname{spd}\left(Q\left(G\right)\right)
			\geq
			\sqrt{
				4\left[\frac{M_1\left(G\right)+2m}{n}-\left(\frac{2m}{n}\right)^2\right]
				+\max_{i\neq j}\gamma_{ij}^{(3)}\left(G\right)
			}.
		\end{equation}
	\end{corollary}
	\begin{proof}
		The diagonal entries of $Q$ are $d_1,\ldots,d_n$, and by
		\eqref{eq:q-ri}, $r_i(Q)=d_i$. Also,
		$\operatorname{tr}(Q)=2m$ and $\operatorname{tr}(Q^2)=M_1\left(G\right)+2m$. Substituting
		these into the definition of $m_{ij}$ in Theorem~\ref{thmij} gives
		$m_{ij}=\vartheta_{ij}$, so that $g_{ij}^{(9)}(Q)=\gamma_{ij}^{(3)}\left(G\right)$,
		and \eqref{eq:mainbound} becomes \eqref{eq:q-spd-mij}.
	\end{proof}
	
	Note that as $\gamma_{ij}^{(3)}\left(G\right)\geq0$, Corollary~\ref{thm:Q-spread}
	improves Lemma~\ref{lem:Qspread-M1} for connected graphs, with
	with equality if and only if
	$\max_{i\neq j}\gamma_{ij}^{(3)}\left(G\right)=0$.
	
	As an application of Theorem~\ref{thm:arbitrary-new-bound}, we obtain the following lower bound for $\operatorname{spd}(Q\left(G\right))$ in terms of the vertex degrees, the number of edges, the first Zagreb index, and the number of common neighbors.
	
	\begin{corollary}\label{thm:Q-new-bound}
		Let $G$ be a simple graph with $n$ vertices and $m$ edges, and let
		$Q=Q\left(G\right)=(q_{ij})$ denote its signless Laplacian matrix. For $i\neq j$, set
		\begin{equation*}
			b_{ij}(Q)
			=
			\frac{M_1\left(G\right)+2m}{2n}
			+
			\frac{d_i^2+d_i+d_j^2+d_j}{4}
			-
			\left(\frac{m}{n}+\frac{d_i+d_j}{4}\right)^2
		\end{equation*}
		and
		\begin{equation*}
			\gamma_{ij}^{(4)}\left(G\right)=
			\begin{cases}
				\dfrac{n+2}{2n}c_{ij},
				& v_i\not\sim v_j,\\[3mm]
				\dfrac{\vartheta_{ij}^{\,\prime2}}{4},
				& v_i\sim v_j \text{ and } \left|\vartheta_{ij}^{\,\prime}\right|\leq\dfrac{n+2}{n},\\[3mm]
				\dfrac{n+2}{2n}\left|\vartheta_{ij}^{\,\prime}\right|-\dfrac{(n+2)^2}{4n^2},
				& v_i\sim v_j \text{ and } \left|\vartheta_{ij}^{\,\prime}\right|>\dfrac{n+2}{n},
			\end{cases}
		\end{equation*}
		where
		\begin{equation*}
			\vartheta_{ij}^{\,\prime}
			=
			\frac{d_i+d_j}{2}+c_{ij}-\frac{2m}{n}.
		\end{equation*}
		Then
		\begin{equation}\label{eq:q-new-bound}
			\operatorname{spd}\left(Q\left(G\right)\right)
			\geq
			2\sqrt{\max_{i\neq j}\left\{b_{ij}(Q)+\gamma_{ij}^{(4)}\left(G\right)\right\}}.
		\end{equation}
	\end{corollary}
	\begin{proof}
		Since $Q$ is Hermitian, $\Delta(Q)=\frac{1}{2}\operatorname{spd}\left(Q\left(G\right)\right)$. The
		diagonal entries of $Q$ are $d_1,\ldots,d_n$, with
		$\operatorname{tr}(Q)=2m$ and $\operatorname{tr}(Q^2)=M_1\left(G\right)+2m$. For $i\neq j$,
		$(Q^2)_{ij}=q_{ij}(d_i+d_j)+c_{ij}$, so $(Q^2)_{ij}=c_{ij}$ if
		$v_i\not\sim v_j$, and $(Q^2)_{ij}=d_i+d_j+c_{ij}$ if
		$v_i\sim v_j$. Substituting these quantities into
		Theorem~\ref{thm:arbitrary-new-bound} and using
		$\operatorname{spd}(Q)=2\Delta(Q)$ gives \eqref{eq:q-new-bound}.
	\end{proof}
	
	Finally, specializing Theorem~\ref{thm:arbitrary-matrix} to $Q\left(G\right)$ yields the following corollary.
	
	\begin{corollary}\label{thm:Q-arbitrary}
		Let $G$ be a connected graph, and let $Q=Q\left(G\right)$ denote its signless Laplacian matrix. For $1\le i,j\le n$, set
		\begin{equation*}
			k_{ij}(Q)=2d_i+2d_j+(d_i-d_j)^2.
		\end{equation*}
		Then
		\begin{equation}\label{eq:Q-arbitrary}
			\operatorname{spd}\left(Q\left(G\right)\right)
			\ge
			\sqrt{\max_{1\le i,j\le n}\left\{k_{ij}(Q)+\gamma_{ij}^{(5)}\left(G\right)\right\}},
		\end{equation}
		where
		\begin{equation*}
			\gamma_{ij}^{(5)}\left(G\right)=
			\begin{cases}
				0,
				& \rho_{ij}(Q)>0 \text{ and } \tau_{ij}(Q)\leq0,\\[1mm]
				\dfrac{\tau_{ij}(Q)^2}{\rho_{ij}(Q)},
				& \rho_{ij}(Q)>0 \text{ and } 0<\tau_{ij}(Q)<2\rho_{ij}(Q),\\[3mm]
				4\left(\tau_{ij}(Q)-\rho_{ij}(Q)\right),
				& \rho_{ij}(Q)>0 \text{ and } \tau_{ij}(Q)\geq2\rho_{ij}(Q),\\[1mm]
				4\max\left\{\tau_{ij}(Q),0\right\},
				& \rho_{ij}(Q)=0,
			\end{cases}
		\end{equation*}
		with
		\begin{equation*}
			\tau_{ij}(Q)
			=
			\frac{M_1\left(G\right)+2m}{n}
			-\left(\frac{2m}{n}\right)^2
			-\frac{k_{ij}(Q)}{4}
			+\left(\frac{2m}{n}-\frac{d_i+d_j}{2}\right)^2,
			\qquad
			\rho_{ij}(Q)
			=
			\left(\frac{2m}{n}-\frac{d_i+d_j}{2}\right)^2.
		\end{equation*}
	\end{corollary}
	\begin{proof}
		Apply Theorem~\ref{thm:arbitrary-matrix} to the Hermitian matrix
		$Q$, using $q_{ii}=d_i$, $q_{ij}=e_{ij}\in\{0,1\}$, and the trace
		identities noted above. The quantities $h_{ij}\left(A\right)$, $\alpha_8$,
		$\beta_8$ of Theorem~\ref{thm:arbitrary-matrix} reduce to
		$k_{ij}(Q)$, $\tau_{ij}(Q)$, $\rho_{ij}(Q)$ as defined above,
		giving \eqref{eq:Q-arbitrary}.
	\end{proof}
	
	\begin{example}\label{ex:graph-comparison-double-star}
		Let $G=S(2,2)$ be the double star on $6$ vertices, formed by
		joining the centers of two copies of $K_{1,2}$ by an edge: centers
		$v_1,v_2$ of degree $3$, joined to each other and each to two
		leaves of degree $1$. Then $n=6$, $m=5$, $M_1\left(G\right)=22$, $\Delta=3$,
		$\delta=1$, and the eigenvalues of $Q\left(G\right)$ are approximately
		$\{0,0.44,1,1,3,4.56\}$, so
		$\operatorname{spd}\left(Q\left(G\right)\right)\approx4.5616$.
		Table~\ref{tab:graph-comparison-double-star} records the bounds
		discussed above, together with Lemma~\ref{lem:andrade} and
		Lemma~\ref{lem:Qspread-M1}.
		\begin{table}[ht]
			\centering
			\begin{tabular}{|l|c|}
				\hline
				Estimate & Lower bound for $\operatorname{spd}\left(Q\left(G\right)\right)$ \\
				\hline
				Lemma~\ref{lem:andrade}, \eqref{eq:andrade1} & $3.46$ \\
				Lemma~\ref{lem:Qspread-M1} & $3.20$ \\
				Corollary~\ref{thm-signless} & $4.06$ \\
				Corollary~\ref{thm:Q-spread} & $3.46$ \\
				Corollary~\ref{thm:Q-new-bound} & $3.83$ \\
				Corollary~\ref{thm:Q-arbitrary} & $3.61$ \\
				Exact value & $4.56$ \\
				\hline
			\end{tabular}
			\caption{Comparison of spread bounds for $Q(S(2,2))$.}
			\label{tab:graph-comparison-double-star}
		\end{table}
	\end{example}
\subsection*{Acknowledgment}
The first author acknowledges the support of the University Grants Commission (UGC), Government of India. The second author acknowledges the support of the Anusandhan National Research Foundation (ANRF), Government of India.

\section*{Declarations}

\subsection*{Funding}
This work was supported by the University Grants Commission (UGC), Government of India, under Grant No. 211610127365; and the Anusandhan National Research Foundation (ANRF), Government of India, under Grant No. ANRF/IRG/2025/000280/MS.

\subsection*{Conflict of interest}
The authors have no conflicts of interest associated with this publication.

\subsection*{Data availability}
No datasets were generated or analyzed in this study.
	\bibliographystyle{plain}

\end{document}